\documentclass[11pt,a4paper]{article}
\usepackage[margin=28mm]{geometry}
\usepackage{iftex,amsmath,amsthm}
\ifPDFTeX
  \usepackage{amssymb}
\else
  \usepackage{fontspec,unicode-math}
\fi
\usepackage{cite}
\usepackage[hidelinks]{hyperref}
\allowdisplaybreaks[1]
\numberwithin{equation}{section}
\newtheoremstyle{citedlemma}{\topsep}{\topsep}{\itshape}{}{\bfseries}{.}{.5em}{\thmname{#1}\thmnumber{ #2}\thmnote{ \normalfont #3}}
\newtheoremstyle{citeddef}{\topsep}{\topsep}{\normalfont}{}{\bfseries}{.}{.5em}{\thmname{#1}\thmnumber{ #2}\thmnote{ \normalfont #3}}
\newtheorem{theorem}{Theorem}[section]
\theoremstyle{citedlemma}
\newtheorem{lemma}[theorem]{Lemma}
\theoremstyle{citeddef}
\newtheorem{definition}[theorem]{Definition}
\DeclareMathOperator{\ran}{ran}
\DeclareMathOperator{\sgn}{sgn}
\DeclareMathOperator{\tr}{tr}
\newcommand{\Hh}{\mathcal H}
\newcommand{\Bb}{\mathcal B}
\newcommand{\Kk}{\mathcal K}
\newcommand{\Sp}{\mathfrak S}
\title{The Hilbert--Schmidt Theorem for a Class of Infinite-Dimensional Hamiltonian Operators}
\author{Junjie Fan$^{1,\ast}$ \quad Alatancang Chen$^{1,2}$ \quad
Yining Zhang$^{2}$ \quad Deyu Wu$^{3}$\\[5pt]
\small $^1$School of Science, Inner Mongolia University of Technology, Hohhot 010051, China\\
\small $^2$School of Mathematical Sciences, Inner Mongolia Normal University, Hohhot 010022, China\\
\small $^3$School of Mathematical Sciences, Inner Mongolia University, Hohhot 010021, China\\
\small $^\ast$Corresponding author: \texttt{fanjunjie@imut.edu.cn}}
\date{}

\begin{document}
\maketitle

\begin{abstract}
Let \(H\) be an infinite-dimensional Hamiltonian operator with compact inverse and suppose that \(L=JH\) is selfadjoint. Put \(S=\sgn L\), \(R=|L|^{-1/2}\), and \(T=RSJR\). We prove that the eigenvectors of \(H\) are complete if and only if those of \(T\) are complete. The same equivalence holds for root vectors. If \(SJ+JS=0\), the compact operator \(T\) is selfadjoint. The Hilbert--Schmidt theorem then yields completeness of the eigenvectors of \(H\), and every eigenvalue of \(H\) is real and semisimple. Without the anticommutation assumption, we obtain completeness of the root vectors when the selfadjoint part \(T_0\) of \(T\) has finite Schatten order and \(T-T_0=T_0C_0\) for some compact \(C_0\). For block operators we characterize the anticommutation condition in terms of the operator entries. We also establish spectral symmetry and symplectic orthogonality of root subspaces. For a coupled Dirichlet Sturm--Liouville system and a periodic system with derivative coupling, we compute the auxiliary operators and compare their spectra with those obtained directly.
\end{abstract}

\noindent\textbf{Keywords:} Infinite-dimensional Hamiltonian operator;
Hilbert--Schmidt theorem; Keldysh theorem; completeness of root vectors;
symplectic orthogonality.

\noindent\textbf{MSC 2020:} 47A70, 47B28, 47A55, 47A10.

\section{Introduction}
\label{sec:introduction}

For a selfadjoint operator with compact inverse, completeness of its eigenvectors follows from the spectral theorem for compact selfadjoint operators. Compactness of the inverse does not give the corresponding conclusion in the nonselfadjoint case: even elliptic pseudodifferential operators can have incomplete systems of root vectors \cite{AgranovichMarkus1989}. Classical approaches to completeness for differential operators use ellipticity and resolvent estimates \cite{Browder1953,Browder1959}; convergence or summability of root-vector expansions is a separate question \cite{Agranovich1976,Agranovich1994}. Keldysh's results \cite{Keldysh1951,Keldysh1971} provide another approach. In the weak-perturbation theorem used here, compactness of the relative perturbation and finite Schatten order of the selfadjoint reference operator are essential to the hypotheses. See also \cite{GohbergKrein1969,Markus1988,GuoWang2006} for this theory and its applications, \cite{Dostanic1991,Radzievskii1973} for related completeness results, and \cite{Shkalikov2016} for perturbations of operators with discrete spectra.

An infinite-dimensional Hamiltonian operator carries an adjoint relation that is not available for a general nonselfadjoint operator. For unbounded block operator matrices, this relation involves the operator domains as well as the formal entries \cite{Tretter2008,ChenJinWu2015,LiuJinEerdun2024}. Spectral results for Hamiltonian block matrices also arise in the study of Riccati equations and invariant subspaces \cite{Wyss2011,WyssJacobZwart2012,TretterWyss2014}. In particular, the Riesz-basis results in \cite{Wyss2011} concern a stronger property than the density of the span of root vectors considered here.

For off-diagonal Hamiltonian operators, Hou and Alatancang
\cite{HouAlatancang2010} studied completeness of eigenfunction systems.
Alatancang and Wu \cite{AlatancangWu2009} and Wu, Chen and Tam
\cite{WuChenTam2026} considered convergence in the sense of Cauchy
principal value. Here we ask whether the eigenvectors or root vectors
span a dense subspace in the original Hilbert space. This question
does not prescribe an ordering of the eigenvalues.

Let \(H\) have compact inverse and suppose that \(L=JH\) is selfadjoint.
Since \(J\) is unitary, \(L\) also has compact inverse. The eigenvectors
of \(L\), however, need not be eigenvectors of \(H\). Put
\(S=\sgn L\) and \(R=|L|^{-1/2}\). When \(SJ+JS=0\),
the factorization \(H^{-1}=R^2(SJ)\) expresses the inverse as a product
of a positive compact operator and a bounded selfadjoint operator.
The reduction to \(R(SJ)R\) belongs to the classical theory of
symmetrizable operators developed by Reid \cite{Reid1951} and
Lax \cite{Lax1954}. In the present setting the Hamiltonian structure
identifies the selfadjoint factor through the action of \(J\) on the
positive and negative spectral subspaces of \(L\).

Section~\ref{sec:main_results} establishes a two-way correspondence
between the root subspaces of \(H\) and \(T=RSJR\) at reciprocal
eigenvalues. The factorizations \(H^{-1}=R(RSJ)\) and \(T=(RSJ)R\)
give bounded maps with dense range in both directions. Under
anticommutation the Hilbert--Schmidt theorem gives eigenvector
completeness without a Schatten-class assumption. For general \(S\)
we use a weak perturbation of the selfadjoint part of \(T\) to obtain
root-vector completeness. Section~\ref{sec:entries} characterizes
anticommutation for Hamiltonian block matrices and gives a separate
relative compactness criterion. Section~\ref{sec:applications}
applies these results to two differential systems.

\section{Preliminaries}
\label{sec:preliminaries}

\subsection{Hamiltonian operators and root subspaces}

All Hilbert spaces are complex and separable, and inner products are linear in the first argument. For a Hilbert space \(\Hh\), write \(\Bb(\Hh)\) and \(\Kk(\Hh)\) for its bounded and compact operators. The symbols \(D(A)\), \(\rho(A)\), and \(\sigma(A)\) denote the domain, resolvent set, and spectrum of an operator \(A\).

\begin{definition}[{\cite{ChenJinWu2015}}]
\label{def:hamiltonian}
Let \(X\) be a Hilbert space. A Hamiltonian block operator on \(X\oplus X\) is a densely defined, closed operator of the form
\[
 H=\begin{pmatrix}A&B_1\\C_1&-A^*\end{pmatrix},\qquad B_1=B_1^*,\quad C_1=C_1^*,
\]
where \(A\) is densely defined and closed and
\[
 D(H)\subseteq (D(A)\cap D(C_1))\oplus(D(B_1)\cap D(A^*)).
\]
Equality holds for the natural block domain used in Section~\ref{sec:applications}.
The block form alone does not imply symplectic selfadjointness. Given \(J\in\Bb(\Hh)\) with \(J^*=-J\) and \(J^2=-I\), we say that \(H\) is \emph{symplectically selfadjoint} if \(JH=(JH)^*\), as an operator equality including domains. For \(X\oplus X\) we take \(J=\bigl(\begin{smallmatrix}0&I\\-I&0\end{smallmatrix}\bigr)\).
\end{definition}

The abstract results use the intrinsic realization \(H=-JL\) on \(\Hh\), with \(L=JH=L^*\) and \(D(L)=D(H)\); a block representation is not needed. We use the skew-Hermitian form
\(\omega(u,v)=\langle Ju,v\rangle\). A conjugation is an antilinear isometric involution.

\begin{definition}[{\cite{Kato1995,WuChenTam2026}}]
For an eigenvalue \(\lambda\) of a closed operator \(A\), the root subspace is
\[
 \mathcal M_\lambda(A)=\bigcup_{m\ge1}\ker(A-\lambda I)^m ,
\]
where each power is taken on its natural domain. A root vector is a nonzero element of this subspace; \(m=1\) gives the eigenspace. 
A family \(\{e_\alpha\}_{\alpha\in\Lambda}\) in a Banach space \(\mathcal B\) is complete in \(\mathcal B\) if
\[
 \overline{\operatorname{span}\{e_\alpha:\alpha\in\Lambda\}}=\mathcal B,
\]
where the closure is taken in the norm of \(\mathcal B\). Completeness of eigenvectors or root vectors of \(A\) is understood in this sense, with \(\mathcal B=\Hh\).
\end{definition}

\subsection{Polar decomposition of a selfadjoint operator}

\begin{definition}[{\cite{ReedSimon1980,Kato1995}}]
\label{def:polar}
Let \(L=L^*\), with spectral measure \(E_L\). The modulus and sign of \(L\) are the operators defined by the spectral functional calculus:
\begin{equation}
\label{eq:modulus_sign}
 |L|=(L^*L)^{1/2}=\int_{\mathbb R}|t|\,\mathrm d E_L(t),
 \qquad S=\sgn L=E_+-E_- ,
\end{equation}
where \(E_+=E_L((0,\infty))\) and \(E_-=E_L((-\infty,0))\), with \(\sgn(0)=0\). The factorization \(L=S|L|\) on \(D(L)\) is the polar decomposition of \(L\). Its partial isometry \(S\) vanishes on \(\ker L\).
\end{definition}

The domain equality \(D(|L|)=D(L)\) follows from \(|t|^2=t^2\). Since \(E_+,E_-\) are mutually orthogonal projections,
\begin{equation}
\label{eq:sign_properties}
 S^*=S,\qquad S^2=E_++E_-=I-E_L(\{0\}),\qquad \|S\|\le1 .
\end{equation}
In particular, \(S\) preserves \(D(L)\) and commutes there with \(L\) and \(|L|\). If \(0\in\rho(L)\), then \(E_L(\{0\})=0\), \(S=S^{-1}\), and \(S(D(L))=D(L)\). In this case \(|L|=SL=LS\) on \(D(L)\). Also,
\begin{equation}
\label{eq:polar_inverse}
 |L|^{-1}=SL^{-1}=L^{-1}S,\qquad R=|L|^{-1/2},\qquad SR=RS .
\end{equation}
Assume \(0\in\rho(L)\) and write \(\Hh_\pm=E_\pm\Hh\).
Since \(E_\pm=(I\pm S)/2\) and \(J\) is unitary, we have
\[
\begin{aligned}
 SJ+JS=0
 &\iff JE_+=E_-J
 \iff JE_-=E_+J\\
 &\iff J\Hh_+=\Hh_-
 \iff J\Hh_-=\Hh_+ .
\end{aligned}
\]
Indeed, \(JE_+J^{-1}\) is the orthogonal projection onto \(J\Hh_+\), and
\(J^2=-I\) interchanges the last two assertions. Thus the condition
specifies how \(J\) acts on the positive and negative spectral subspaces
of \(L\). It imposes no commutation requirement on \(J\) and \(|L|\).

\subsection{Compact spectral theory and perturbations}

\begin{lemma}[{\cite{RieszSzNagy1990,ReedSimon1980}}]
\label{lem:compact_sa}
A compact selfadjoint operator has an orthonormal eigenbasis. If it is injective, all members of the basis have nonzero eigenvalues.
\end{lemma}

The Hilbert--Schmidt spectral theorem does not require the operator to belong to \(\Sp_2\). For \(p>0\), \(\Sp_p(\Hh)\) consists of the compact operators whose singular values, with multiplicities, belong to \(\ell^p\). Membership for some finite \(p>0\) is called finite Schatten order \cite{Simon2005}.

\begin{lemma}[{\cite{Keldysh1971,GohbergKrein1969,GuoWang2006}}]
\label{lem:keldysh_classical}
Suppose \(A_0\) is compact, selfadjoint, injective, and of finite Schatten order. If \(C_0\) is compact and \(I+C_0\) is invertible, then the root vectors of \(A_0(I+C_0)\) corresponding to its nonzero eigenvalues are complete.
\end{lemma}

The product formulation in \cite[Theorem~1]{GuoWang2006} is stated for \(p\ge1\); if \(0<p<1\), \(\Sp_p\subset\Sp_1\). Compactness of \(A_0C_0\) alone does not replace the compactness assumption on \(C_0\).

We shall also use the following Dirichlet realization in Section~\ref{subsec:sturm_liouville}.

\begin{lemma}[{\cite{Naimark1967,Naimark1968,Zettl2005}}]
\label{lem:dirichlet}
Let \(a\in W^{1,\infty}(0,\ell)\) and \(c\in L^\infty(0,\ell)\) be real,
with \(a\ge a_*>0\) and \(c\ge c_*>0\) almost everywhere. Then
\[
 Au=-(au')'+cu,\qquad D(A)=H^2(0,\ell)\cap H^1_0(0,\ell),
\]
defines a selfadjoint operator on \(L^2(0,\ell)\) with \(A\ge c_*I\)
and compact inverse.
\end{lemma}

\begin{proof}
Consider the Dirichlet form
\[
 \mathfrak a[u,v]=\int_0^\ell
 (au'\overline{v'}+cu\overline v)\,\mathrm dx,\qquad
 u,v\in H^1_0(0,\ell).
\]
Its form norm is equivalent to the \(H^1\)-norm. The form is thus closed
and determines a selfadjoint operator bounded below by \(c_*I\).
If \(u\) belongs to its operator domain, then \(-(au')'+cu\in L^2\)
in the distributional sense. Hence \(au'\in H^1\), and
\(1/a\in W^{1,\infty}\) implies \(u'\in H^1\).
Conversely, integration by parts shows that every
\(u\in H^2\cap H^1_0\) belongs to the operator domain and gives the
stated action. Coercivity bounds \(A^{-1}\) from \(L^2\) into \(H^1_0\).
The embedding \(H^1_0(0,\ell)\hookrightarrow L^2(0,\ell)\) is compact.
\end{proof}

\section{Main Results}
\label{sec:main_results}

Let \(H:D(H)\subset\Hh\to\Hh\) be densely defined and closed, and let
\(J\in\Bb(\Hh)\) satisfy \(J^*=-J\) and \(J^2=-I\).
In this section and Section~\ref{sec:entries} we assume
\begin{equation}
\label{eq:standing}
 JH=(JH)^*,\qquad H\text{ has a compact inverse}.
\end{equation}
By this we mean that \(H:D(H)\to\Hh\) is bijective and its inverse
is a compact operator on \(\Hh\). In particular, \(0\in\rho(H)\).
Set \(L=JH\) on \(D(L)=D(H)\). Then \(L=L^*\) and \(H=-JL\).
Since \(J^{-1}=-J\), we have \(0\in\rho(H)\) if and only if
\(0\in\rho(L)\), and in that case
\begin{equation}
\label{eq:inverse_equivalence}
 L^{-1}=-H^{-1}J,\qquad H^{-1}=L^{-1}J.
\end{equation}
Thus compactness of either inverse is equivalent to compactness of the other.

Let \(S\) and \(R\) be as in Definition~\ref{def:polar} and \eqref{eq:polar_inverse}. By \eqref{eq:standing}, \(R^2=SL^{-1}\) is positive and compact. Its positive square root \(R\) is compact by Lemma~\ref{lem:compact_sa}. Moreover, \(R\) is injective, and
\[
 \overline{\ran R}=(\ker R^*)^\perp=\Hh.
\]
In fact \(\ran R=D(|L|^{1/2})\) by the spectral calculus. In infinite dimensions this dense range is proper, since a compact operator cannot have a bounded inverse on all of \(\Hh\). The auxiliary operator
\begin{equation}
\label{eq:auxiliary_operator}
 T=RSJR
\end{equation}
is compact and injective. From \(H=-JL\) and \(J^{-1}=-J\),
\[
 H^{-1}=L^{-1}J=R^2SJ .
\]
This factorization will be used in both directions of the following correspondence.

\begin{lemma}
\label{lem:transfer}
For every \(\mu\ne0\) and integer \(m\ge1\), \(R\) maps
\(\ker(T-\mu I)^m\) bijectively onto \(\ker(H-\mu^{-1}I)^m\).
Moreover, the eigenvectors of \(T\) are complete in \(\Hh\) if and only
if the eigenvectors of \(H\) are complete in \(\Hh\). The same
equivalence holds for the root vectors.
\end{lemma}

\begin{proof}
All powers are taken on their natural domains. In particular,
\(D((H-\lambda I)^k)=D(H^k)\) for every \(k\ge1\) and \(\lambda\in\mathbb C\).
Write \(K=RSJ\) and \(F=H^{-1}\), so \(F=RK\), \(T=KR\), and
\begin{equation}
\label{eq:intertwining_relation}
 FR=RT,\qquad KF=TK .
\end{equation}
Fix \(\mu\ne0\) and \(m\ge1\), and set \(E_m=\ker(F-\mu I)^m\) and \(G_m=\ker(T-\mu I)^m\).
From \eqref{eq:intertwining_relation},
\[
 (F-\mu I)^mR=R(T-\mu I)^m,\qquad
 (T-\mu I)^mK=K(F-\mu I)^m .
\]
It follows that \(RG_m\subset E_m\) and \(KE_m\subset G_m\). On \(E_m\), the operator \(N=(F-\mu I)|_{E_m}\) satisfies \(N^m=0\), and
\[
 (F|_{E_m})^{-1}=\mu^{-1}\sum_{j=0}^{m-1}(-\mu^{-1}N)^j .
\]
Thus \(x\in E_m\) can be written as \(Fy\) for \(y=(F|_{E_m})^{-1}x\in E_m\). Since \(x=RKy\) and \(Ky\in G_m\), one has \(E_m=RG_m\). Injectivity of \(R\) gives bijectivity.

Also, \(E_m\subset \ran F=D(H)\) and \(H|_{E_m}=(F|_{E_m})^{-1}\). In particular \(H(E_m)\subset E_m\); the domain of every power of \(H\) contains \(E_m\). The displayed inverse formula shows that \(H|_{E_m}-\mu^{-1}I\) is a polynomial in \(N\) with zero constant term. Its \(m\)th power vanishes, so
\[
 E_m\subset\ker(H-\mu^{-1}I)^m.
\]
Conversely, let \(x\in\ker(H-\mu^{-1}I)^m\) and set \(M=H-\mu^{-1}I\). The subspace
\[
 W_x=\operatorname{span}\{x,Mx,\ldots,M^{m-1}x\}
\]
lies in \(D(H)\) since \(x\in D(M^m)\). As \(M^m x=0\),
we have \(MW_x\subseteq W_x\), hence \(HW_x\subseteq W_x\).
Induction gives \(W_x\subseteq D(H^k)\) for all \(k\ge1\).
On \(W_x\), the restriction \(H|_{W_x}=\mu^{-1}I_{W_x}+M|_{W_x}\)
is invertible because \(\mu\ne0\) and \((M|_{W_x})^m=0\).
Its inverse agrees with \(F|_{W_x}\) by uniqueness of the preimage
under \(H\). Thus
\[
 F|_{W_x}=(H|_{W_x})^{-1}=\mu\sum_{j=0}^{m-1}(-\mu M|_{W_x})^j .
\]
Hence \((F-\mu I)^m x=0\), which proves the reverse inclusion. We have shown that
\begin{equation}
\label{eq:kernel_transfer}
 R G_m=E_m=\ker(H-\mu^{-1}I)^m,\qquad K E_m\subseteq G_m .
\end{equation}

For the completeness assertions, let \(\mathcal V_T\) and
\(\mathcal V_H\) be the linear spans of the eigenvectors of \(T\) and
\(H\), respectively. Since both operators are injective, taking \(m=1\)
and letting \(\mu\) range over the nonzero complex numbers in
\eqref{eq:kernel_transfer} gives
\[
 R\mathcal V_T=\mathcal V_H,\qquad K\mathcal V_H\subseteq\mathcal V_T .
\]
The same relations hold for the spans of the root vectors by taking
the union over \(m\) at each \(\mu\). In either case \(R\) and \(K\)
are bounded and \(\ran K=\ran R\), since \(SJ\) is unitary.
If \(\overline{\mathcal V_T}=\Hh\), continuity gives
\[
 \ran R\subseteq\overline{R\mathcal V_T}=\overline{\mathcal V_H}.
\]
Conversely, if \(\overline{\mathcal V_H}=\Hh\), then
\[
 \ran K\subseteq\overline{K\mathcal V_H}\subseteq\overline{\mathcal V_T}.
\]
Density of the two ranges proves both equivalences.
\end{proof}

\subsection{A Hilbert--Schmidt-type completeness theorem}

\begin{theorem}
\label{thm:hilbert_schmidt}
Under \eqref{eq:standing}, if \(SJ+JS=0\), the eigenvectors of \(H\) are complete in \(\Hh\). Moreover, the spectrum of \(H\) is real and every eigenvalue is semisimple, that is,
\[
 \ker(H-\lambda I)^m=\ker(H-\lambda I),\qquad m\ge1,\quad\lambda\in\sigma(H).
\]
\end{theorem}

\begin{proof}
The adjoint identity \(T^*=-RJSR\) and the hypothesis \(SJ=-JS\) give \(T=T^*\). By Lemma~\ref{lem:compact_sa}, choose an orthonormal basis \(\{w_n\}\) with \(Tw_n=\mu_n w_n\). Since \(T\) is injective, \(\mu_n\ne0\). Lemma~\ref{lem:transfer} gives
\[
 H(Rw_n)=\mu_n^{-1}Rw_n .
\]
If \(x\perp Rw_n\) for all \(n\), then \(\langle Rx,w_n\rangle=\langle x,Rw_n\rangle=0\) for all \(n\). Thus \(Rx=0\), which implies \(x=0\). The eigenvectors \(Rw_n\) are therefore complete in \(\Hh\).

Since \(H^{-1}\) is compact and \(0\in\rho(H)\), every spectral point
\(\lambda\) of \(H\) is a nonzero eigenvalue \cite{DunfordSchwartz1963}.
By \eqref{eq:kernel_transfer}, \(\lambda^{-1}\) is an eigenvalue of
the selfadjoint operator \(T\), so \(\lambda\) is real. Selfadjointness
also gives
\[
 \ker(T-\lambda^{-1}I)^m=\ker(T-\lambda^{-1}I)
 \qquad(m\ge1).
\]
Applying \(R\) to both sides and using \eqref{eq:kernel_transfer}
again proves semisimplicity.
\end{proof}

\subsection{A Keldysh-type completeness theorem}

Write
\begin{equation}
\label{eq:keldysh_decomposition}
 T=T_0+Q,\qquad T_0=\tfrac12 R(SJ-JS)R,\qquad
 Q=\tfrac12 R(SJ+JS)R .
\end{equation}
The operators \(T_0\) and \(Q\) are compact, with \(T_0=T_0^*\) and \(Q=-Q^*\).

\begin{theorem}
\label{thm:keldysh}
In addition to \eqref{eq:standing}, suppose \(T_0\in\Sp_p(\Hh)\) for some \(p>0\). If
\begin{equation}
\label{eq:keldysh_condition}
 Q=T_0C_0\qquad\text{for some } C_0\in\Kk(\Hh),
\end{equation}
then the root vectors of \(H\) are complete in \(\Hh\).
\end{theorem}

\begin{proof}
Since \(T=T_0(I+C_0)\) and \(T\) is injective,
\[
 \ker(I+C_0)\subseteq\ker T=\{0\}.
\]
The Fredholm alternative for the compact operator \(C_0\) implies that
\(I+C_0\) is boundedly invertible \cite{RieszSzNagy1990}. Consequently,
\[
 T_0=T(I+C_0)^{-1}
\]
is injective. Thus injectivity of the reference operator follows from
\eqref{eq:keldysh_condition}. By \eqref{eq:keldysh_decomposition},
\(T_0\) is compact and selfadjoint, and it has finite Schatten order
by hypothesis. Lemma~\ref{lem:keldysh_classical} now gives
\[
 \overline{\operatorname{span}\bigcup_{\mu\in\sigma_p(T)\setminus\{0\}}
                 \mathcal M_\mu(T)}=\Hh ,
\]
where \(\sigma_p(T)\) denotes the point spectrum. For every \(\mu\ne0\), Lemma~\ref{lem:transfer} identifies \(R\mathcal M_\mu(T)\) with \(\mathcal M_{\mu^{-1}}(H)\). The span of these images is dense in \(\ran R\), hence dense in \(\Hh\).
\end{proof}

\subsection{Spectral symmetry and symplectic orthogonality}

\begin{theorem}
\label{thm:spectral_properties}
Under \eqref{eq:standing}, the following assertions hold.
\begin{enumerate}
 \item[\textup{(i)}] The spectrum is symmetric about the imaginary axis, i.e.,
 \[
   \overline{\sigma(H)}=-\sigma(H).
 \]
 Here \(\overline{\sigma(H)}=\{\overline{\lambda}:\lambda\in\sigma(H)\}\).
 If \(H\) commutes with a conjugation preserving \(D(H)\), then
 \(\overline{\sigma(H)}=\sigma(H)\) as well.
 \item[\textup{(ii)}] If \(\lambda,\mu\) are eigenvalues of \(H\) with \(\lambda+\overline{\mu}\ne0\), then
 \[
   \omega(u,v)=0,\qquad
   u\in\mathcal M_\lambda(H),\quad v\in\mathcal M_\mu(H).
 \]
\end{enumerate}
\end{theorem}

\begin{proof}
Since \(H=-JL\), one has \(H^*=LJ\). Explicitly,
\(D(H^*)=\{u:Ju\in D(L)\}=JD(H)\), which is also the domain of \(JHJ^{-1}\). Using \(J^{-1}=-J\) gives \(H^*=-JHJ^{-1}\) on this domain. By the adjoint spectral identity and invariance under bounded similarity \cite{Kato1995},
\[
 \overline{\sigma(H)}=\sigma(H^*)=\sigma(-H)=-\sigma(H).
\]
If \(\mathcal C\) is the indicated conjugation, \(H\mathcal Cu=\overline\lambda\,\mathcal Cu\) whenever \(Hu=\lambda u\). Every spectral point of \(H\) is an eigenvalue because \(H^{-1}\) is compact \cite{DunfordSchwartz1963}. Thus in this case the spectrum is invariant under both reflections, with the possible coincident values among \(\lambda,\overline\lambda,-\lambda,-\overline\lambda\).

For \(x,y\in D(H)\), \(H^*J+JH=0\) on \(D(H)\) gives
\[
 \omega((H-\lambda I)x,y)=-\omega(x,(H+\overline{\lambda}I)y).
\]
Choose \(m,n\ge1\) with \((H-\lambda I)^m u=0\) and \((H-\mu I)^n v=0\). On the \(H\)-invariant span of \(v,(H-\mu I)v,\ldots,(H-\mu I)^{n-1}v\), the operator \(H+\overline\lambda I\) is the sum of \((\mu+\overline\lambda)I\) and a nilpotent operator. It is therefore invertible there. Choose \(y\) in this span satisfying \(v=(H+\overline\lambda I)^m y\). This invariant subspace lies in \(D(H^k)\) for every \(k\ge1\). Since \(u\in D((H-\lambda I)^m)\), the identity can be iterated \(m\) times with this choice of \(y\). It gives
\[
 \omega(u,v)=\omega\bigl(u,(H+\overline\lambda I)^m y\bigr)
   =(-1)^m\omega\bigl((H-\lambda I)^m u,y\bigr)=0 .
\]
\end{proof}

\section{Hamiltonian Block Operator Matrices}
\label{sec:entries}

\subsection{A characterization of anticommutation}

Return to the canonical \(J\) of Definition~\ref{def:hamiltonian} and write
\[
 H=\begin{pmatrix}A&B_1\\ C_1&-A^*\end{pmatrix}.
\]
Here \(B_1,C_1\) denote entries of \(H\). The abstract assumptions
\eqref{eq:standing} remain in force. First observe that
\(|H|=|L|\), since \(J\) is unitary. Thus the unitary factor \(U\)
in the polar decomposition of \(H\) is \(-JS\). In particular,
\[
 U^*-U=SJ+JS .
\]
The hypothesis of Theorem~\ref{thm:hilbert_schmidt} is therefore
equivalent to selfadjointness of the polar factor of \(H\).
We now characterize this condition in terms of the entries. The unitary
operator
\[
 \mathcal P=\frac1{\sqrt2}\begin{pmatrix}I&I\\ iI&-iI\end{pmatrix}
 \quad\text{satisfies}\quad
 \mathcal P^*J\mathcal P=\operatorname{diag}(iI,-iI).
\]
Set
\[
 M=\mathcal P^*\begin{pmatrix}C_1&-A^*\\-A&-B_1\end{pmatrix}\mathcal P,
 \qquad D(M)=\mathcal P^*D(H).
\]
If the two component domains differ, we use the bounded inverse
\[
 M^{-1}=\begin{pmatrix}P&Z_0\\Z_0^*&Q_0\end{pmatrix}.
\]
Its entries are determined by the original blocks. For example,
to obtain the second column at \(f\in X\), solve
\(C_1x-A^*y=f/\sqrt2\), \(-Ax-B_1y=-if/\sqrt2\) on \(D(H)\)
and apply \(\mathcal P^*\) to \((x,y)^{\mathsf T}\).
The first column is obtained by replacing \(-i\) by \(i\).
For a nonnegative bounded operator, strict positivity below means
positivity of its quadratic form on every nonzero vector, without
a uniform lower bound.

\begin{theorem}\label{thm:rotation}
Assume \eqref{eq:standing}. The following conditions are equivalent.
\begin{enumerate}
\item[\textup{(i)}] \(SJ+JS=0\).
\item[\textup{(ii)}] \(Z_0\) is injective with dense range and its
unitary polar factor \(W_0\), defined by \(Z_0=W_0|Z_0|\), satisfies
\[
 PW_0=W_0Q_0,\qquad |Z_0|+Q_0>0,\qquad |Z_0|-Q_0>0 .
\]
\end{enumerate}
Suppose in addition that \(D(H)=\mathcal D\oplus\mathcal D\).
Define on \(\mathcal D\)
\begin{equation}\label{eq:directentries}
 D_\pm=\tfrac12\bigl(C_1-B_1\pm i(A-A^*)\bigr),\qquad
 Z=\tfrac12\bigl(B_1+C_1+i(A+A^*)\bigr).
\end{equation}
Then \textup{(i)} is also equivalent to the following condition.
\begin{enumerate}
\item[\textup{(iii)}] There is a unitary \(W\) on \(X\) with
\(W\mathcal D=\mathcal D\) such that, on \(\mathcal D\),
\begin{equation}\label{eq:directtest}
 D_+W=WD_-,\qquad
 W^*Z+D_-\ge0,\qquad W^*Z-D_-\ge0 .
\end{equation}
\end{enumerate}
The inequalities mean that both quadratic forms are real and
nonnegative. If \(Z\) is closed and has dense range, the only possible
\(W\) is the polar factor of \(Z\). In that case one checks injectivity
of \(Z\), takes \(Z=W|Z|\), and tests domain invariance, the first
identity in \eqref{eq:directtest}, and \(|Z|\pm D_-\ge0\).
\end{theorem}

\begin{proof}
In the coordinates of \(\mathcal P\), anticommutation with \(J\)
forces both diagonal entries of the sign to vanish. A selfadjoint
unitary of this form is precisely
\[
 E_W=\begin{pmatrix}0&W\\ W^*&0\end{pmatrix}
\]
for a unitary \(W\) on \(X\). We use the following observation for
\(N=M\) and \(N=M^{-1}\). Both are selfadjoint injections and
\(\sgn M=\sgn(M^{-1})=\mathcal P^*S\mathcal P\) by spectral calculus.
For either choice of \(N\), the identity \(\sgn N=E_W\) is equivalent
to \(E_WN\) being selfadjoint and nonnegative on \(D(N)\).
Indeed, in that case \(N=E_W(E_WN)\) is its polar decomposition,
with unique unitary factor because \(N\) is injective with dense range.

First take \(N=M^{-1}\). Conjugation by \(V=\operatorname{diag}(W,I)\)
gives
\[
 V^*E_W N V=
 \begin{pmatrix} Z_0^*W&Q_0\\ W^*PW&W^*Z_0\end{pmatrix}.
\]
If \(E_WN\) is positive, it is injective and hence strictly positive.
Its lower diagonal entry \(W^*Z_0\) is strictly positive as well.
Thus \(Z_0=W(W^*Z_0)\) is its polar decomposition, \(Z_0\) is
injective with dense range, and \(W=W_0\). Selfadjointness also gives
\(W^*PW=Q_0\). Conversely, with \(W=W_0\) and this last identity,
the displayed matrix has equal diagonal entries \(|Z_0|\) and equal
off-diagonal entries \(Q_0\). The unitary
\[
 F=\frac1{\sqrt2}\begin{pmatrix}I&I\\ I&-I\end{pmatrix}
\]
diagonalizes it into \(|Z_0|+Q_0\) and \(|Z_0|-Q_0\). This proves
the necessity and sufficiency of both inequalities in \textup{(ii)}.

Now assume the common domain hypothesis. Then \(D(M)=\mathcal D^2\)
and direct multiplication gives
\[
 M=\begin{pmatrix}D_+&Z\\ Z^\natural&D_-\end{pmatrix},\qquad
 Z^\natural=\tfrac12\bigl(B_1+C_1-i(A+A^*)\bigr)\big|_{\mathcal D}.
\]
Only the pairing identity
\(\langle Zx,y\rangle=\langle x,Z^\natural y\rangle\)
on \(\mathcal D\) is needed. If \(E_W=\sgn M\), then \(E_W\)
preserves \(D(M)\) in both directions, so \(W\mathcal D=\mathcal D\).
For any such \(W\),
\[
 V^*E_W M V=
 \begin{pmatrix} Z^\natural W&D_-\\ W^*D_+W&W^*Z\end{pmatrix}
 \quad\text{on }\mathcal D^2 .
\]
Symmetry of this matrix is equivalent to \(W^*D_+W=D_-\) and
symmetry of \(W^*Z\), since the latter implies
\(Z^\natural W=W^*Z\) on \(\mathcal D\) by the pairing identity.
In this case \(F\) again diagonalizes the matrix, now into
\(W^*Z+D_-\) and \(W^*Z-D_-\). This proves necessity.
Conversely, \eqref{eq:directtest} implies symmetry of \(W^*Z\)
by polarization and makes the displayed matrix nonnegative.
Symmetry here suffices for selfadjointness because
\[
 (E_WM)^*=ME_W,\qquad D(ME_W)=E_WD(M)=D(M).
\]
The polar decomposition observation proves \textup{(i)}.

Let \(Z\) be closed with dense range and assume that
\textup{(iii)} holds. Put \(d=\|M^{-1}\|^{-1}>0\).
Since \(E_WM=|M|\ge dI\), compression gives \(W^*Z\ge dI\).
This closed symmetric operator has closed range by the lower bound
and dense range by hypothesis. It is therefore onto, and its bounded
everywhere defined inverse is symmetric, hence selfadjoint.
Thus \(W^*Z\) is positive selfadjoint and equals \(|Z|\).
This also proves injectivity of \(Z\) and uniqueness of the candidate.
\end{proof}

To recover the scalar condition, suppose \(B_1,C_1\) are uniformly positive
on the common domain and \(A=A^*=\tau(B_1+C_1)\) there for real \(\tau\).
Then \(D_+=D_-=(C_1-B_1)/2\). Taking
\(W=(1+2i\tau)(1+4\tau^2)^{-1/2}I\) gives
\[
 W^*Z\pm D_-=\tfrac12\bigl(\sqrt{1+4\tau^2}(B_1+C_1)\pm(C_1-B_1)\bigr)\ge0.
\]
The next construction shows that this scalar condition is strictly
stronger than anticommutation.

Let \(X=\ell^2(\mathbb N;\mathbb C^2)\)
and take \(A,B_1,C_1\) to act on the \(n\)th component by \(n\widehat A,n\widehat B,n\widehat C\),
respectively, where
\[
 \widehat A=\begin{pmatrix}0&-1\\1&4\end{pmatrix},\quad
 \widehat B=\begin{pmatrix}5&-2\\-2&3\end{pmatrix},\quad
 \widehat C=\begin{pmatrix}5&2\\2&3\end{pmatrix}.
\]
All three matrices are invertible and \(\widehat B,\widehat C\) are positive.
The common domain is
\(\mathcal D=\{x:\sum_{n\ge1}n^2\|x_n\|^2<\infty\}\).
Here \(\widehat A\ne \widehat A^*\) and \(\widehat B\widehat C\ne \widehat C\widehat B\).
On the first component \eqref{eq:directentries} gives
\[
 Z_1=\operatorname{diag}(5,3+4i),\qquad
 D_{-,1}=\begin{pmatrix}0&2+i\\2-i&0\end{pmatrix},
 \qquad D_{+,1}=\overline{D_{-,1}}.
\]
Take \(W\) to act on every component by
\(W_1=\operatorname{diag}(1,(3+4i)/5)\).
Then \(D_{+,1}W_1=W_1D_{-,1}\) and \(W_1^*Z_1=5I\).
The two matrices \(5I\pm D_{-,1}\) have eigenvalues
\(5\pm\sqrt5\). By the calculation in the proof, \(E_WM\) is
unitarily equivalent to the direct sum of \(n(5I\pm D_{-,1})\).
In particular \(M\) is a selfadjoint direct sum of Hermitian blocks
on \(\mathcal D^2\), with inverse blocks of norm
\(1/[n(5-\sqrt5)]\). This verifies \eqref{eq:standing}.
Theorems~\ref{thm:rotation} and~\ref{thm:hilbert_schmidt} apply,
although \(A\) cannot equal any real scalar multiple of \(B_1+C_1\).

\subsection{A relative compactness criterion}

Failure of anticommutation alone gives no completeness criterion.
For the next result we apply Lemma~\ref{lem:keldysh_classical}
directly to a boundedly similar copy of \(H^{-1}\). This avoids
computing \(S\) and does not require a factorization of \(Q\).

\begin{theorem}\label{thm:relativeblocks}
Suppose \(B_1\) is uniformly positive and selfadjoint,
\(B_1^{-1}\in\Sp_p(X)\) for some \(p>0\),
\(D(B_1)\subseteq D(A)\cap D(A^*)\cap D(C_1)\), and
\(D(H)=D(B_1)\oplus D(B_1)\). If, for some \(r>0\),
\[
 AB_1^{-1},\qquad A^*B_1^{-1},\qquad (C_1-rB_1)B_1^{-1}
 \quad\text{are compact on }X,
\]
then the root vectors of \(H\) are complete in \(X\oplus X\).
\end{theorem}
\begin{proof}
Let \(V=\operatorname{diag}(I,\sqrt r\,I)\). On \(D(B_1)\oplus D(B_1)\),
\[
 \widehat H=V^{-1}HV=H_0+E,\quad
 H_0=\sqrt r\begin{pmatrix}0&B_1\\B_1&0\end{pmatrix},\quad
 E=\begin{pmatrix}A&0\\r^{-1/2}(C_1-rB_1)&-A^*\end{pmatrix}.
\]
The inverse of \(H_0\) is a selfadjoint injection in \(\Sp_p(\Hh)\).
By hypothesis,
\[
 \mathsf{Y}=EH_0^{-1}=
 \begin{pmatrix}
 0&r^{-1/2}AB_1^{-1}\\
 -r^{-1/2}A^*B_1^{-1}&r^{-1}(C_1-rB_1)B_1^{-1}
 \end{pmatrix}
\]
is compact. Since \(\widehat H=(I+\mathsf{Y})H_0\) and both operators
\(\widehat H,H_0\) are bijective onto \(\Hh\), \(I+\mathsf{Y}\) is boundedly
invertible. With \(\mathsf{Y}_1=-(I+\mathsf{Y})^{-1}\mathsf{Y}\) we have
\[
 \widehat H^{-1}=H_0^{-1}(I+\mathsf{Y}_1),\qquad I+\mathsf{Y}_1=(I+\mathsf{Y})^{-1}.
\]
Lemma~\ref{lem:keldysh_classical} gives completeness of the root
vectors of \(\widehat H^{-1}\) at nonzero eigenvalues. Bounded
similarity transfers this conclusion to \(H^{-1}\), and the
identity of the root subspaces for \(H^{-1}\) and \(H\) at reciprocal
eigenvalues, proved in Lemma~\ref{lem:transfer}, finishes the proof.
\end{proof}

\section{Applications to Differential Operators}
\label{sec:applications}

\subsection{A coupled Sturm--Liouville Hamiltonian system}
\label{subsec:sturm_liouville}

Let \(X=L^2(0,\ell;\mathbb C)\), \(\Hh=X\oplus X\), and
\[
 Aq=-(aq')'+cq,\qquad Bp=-(bp')'+dp,\qquad
 D(A)=D(B)=H^2(0,\ell)\cap H^1_0(0,\ell).
\]
Here \(a,b\in W^{1,\infty}(0,\ell)\) and \(c,d\in L^\infty(0,\ell)\) are real, with \(a\ge a_*>0\), \(b\ge b_*>0\), \(c\ge c_*>0\), and \(d\ge d_*>0\) almost everywhere. By Lemma~\ref{lem:dirichlet}, \(A\) and \(B\) are strictly positive and selfadjoint, with compact inverses.

For real-valued fields the quadratic energy is
\[
 \mathcal E[q,p]=\tfrac12\int_0^\ell
   \bigl(b|p'|^2+d|p|^2-a|q'|^2-c|q|^2\bigr)\,dx .
\]
For variations \(\eta,\zeta\in H^1_0(0,\ell)\), integration by parts gives
\[
 \begin{split}
 \delta\mathcal E[q,p](\eta,\zeta)
 &=\int_0^\ell (bp'\zeta'+dp\zeta-aq'\eta'-cq\eta)\,dx\\
 &=\langle -Aq,\eta\rangle+\langle Bp,\zeta\rangle ,
 \qquad (q,p)\in D(A)\oplus D(B).
 \end{split}
\]
Thus \(\delta_q\mathcal E=-Aq\) and \(\delta_p\mathcal E=Bp\). The canonical equations \(q_t=Bp\), \(p_t=Aq\) give the differential Hamiltonian
\begin{equation}
\label{eq:app1_H}
 H=\begin{pmatrix}0&B\\A&0\end{pmatrix},
 \qquad D(H)=D(A)\oplus D(B).
\end{equation}
We use this operator for the spectral problem, without assuming that it generates a strongly continuous time-evolution group on \(\Hh\).

With \(J\) as in Definition~\ref{def:hamiltonian},
\[
 L=\begin{pmatrix}A&0\\0&-B\end{pmatrix},\qquad
 L^{-1}=\begin{pmatrix}A^{-1}&0\\0&-B^{-1}\end{pmatrix},\qquad
 |L|=\begin{pmatrix}A&0\\0&B\end{pmatrix},\qquad
 S=\begin{pmatrix}I&0\\0&-I\end{pmatrix}.
\]
Thus \(L=L^*\) and \(L^{-1}\) is compact. By \eqref{eq:inverse_equivalence}, \(H\) satisfies \eqref{eq:standing}. Moreover, \(SJ+JS=0\). Theorem~\ref{thm:hilbert_schmidt} applies. No commutation between \(A\) and \(B\) is used.
In the notation of Theorem~\ref{thm:rotation}, the entries \(A,B_1,C_1\)
correspond here to \(0,B,A\), respectively. In \eqref{eq:directentries} we have
\(Z=(A+B)/2\) and \(D_+=D_-=(A-B)/2\). With \(W=I\) the
two inequalities in \eqref{eq:directtest} reduce to positivity of
\(A\) and \(B\). The operators \(R\) and \(T\) are
\begin{equation}
\label{eq:app1_T}
 R=\begin{pmatrix}A^{-1/2}&0\\0&B^{-1/2}\end{pmatrix},\qquad
 T=\begin{pmatrix}0&\mathsf{G}\\\mathsf{G}^*&0\end{pmatrix},\qquad
 \mathsf{G}=A^{-1/2}B^{-1/2}.
\end{equation}
Both \(\mathsf{G}\) and \(\mathsf{G}^*\) are injective. Applying Lemma~\ref{lem:compact_sa} to \(\mathsf{G}^*\mathsf{G}\) gives the singular system
\[
 \mathsf{G}g_n=\sigma_n f_n,\qquad \mathsf{G}^*f_n=\sigma_n g_n,\qquad \sigma_n>0,
\]
with \(f_n\) and \(g_n\) unit vectors. The singular vectors satisfy \(f_n=\sigma_n^{-1}\mathsf{G}g_n\). Their orthonormality follows from \(\mathsf{G}^*\mathsf{G}g_n=\sigma_n^2g_n\), and their span is dense because \(\overline{\ran \mathsf{G}}=(\ker \mathsf{G}^*)^\perp=X\). Since \(\{g_n\}\) is an orthonormal basis of \(X\), the vectors
\[
 w_n^\pm=\frac{1}{\sqrt2}\begin{pmatrix} f_n\\ \pm g_n \end{pmatrix},
 \qquad Tw_n^\pm=\pm\sigma_n w_n^\pm ,
\]
form an orthonormal basis of \(\Hh\). Lemma~\ref{lem:transfer} gives the corresponding eigenpairs of \(H\):
\[
 \lambda_n^\pm=\pm\sigma_n^{-1},\qquad
 u_n^\pm=2^{-1/2}\bigl(A^{-1/2}f_n,\ \pm B^{-1/2}g_n\bigr)^{\mathsf T}.
\]

The pairing of these vectors follows from the two singular-vector identities:
\[
 \begin{aligned}
 \omega(u_n^s,u_m^t)
 &=\frac{s}{2}\langle \mathsf{G}g_n,f_m\rangle
   -\frac{t}{2}\langle f_n,\mathsf{G}g_m\rangle\\
 &=\frac{s-t}{2}\sigma_n\delta_{nm},
 \qquad s,t\in\{+1,-1\}.
 \end{aligned}
\]
Here \(\delta_{nm}\) is the Kronecker delta. Thus the singular-vector construction gives both the spectral pairing \(\lambda_n^-=-\lambda_n^+\) and the orthogonality in Theorem~\ref{thm:spectral_properties}, even when \(A\) and \(B\) do not commute. In the direct differential problem, elimination of \(p=\lambda^{-1}Aq\) gives
\[
 BAq=\lambda^2 q,\qquad
 D(BA)=\{q\in D(A):Aq\in D(B)\}.
\]
The condition on the product domain ensures that the recovered \(p\) satisfies the original Dirichlet condition. The computation with \(T\), in contrast, uses only the compact inverse square roots on \(X\).

\smallskip
Take \(\ell=\pi\), \(A=-d^2/dx^2+I\), and \(B=-2d^2/dx^2+3I\) with the same Dirichlet domains. Let
\[
 e_n(x)=\sqrt{\frac2\pi}\sin(nx),\qquad
 \alpha_n=n^2+1,\quad \beta_n=2n^2+3,\qquad n\ge1 .
\]
Since \(A e_n=\alpha_n e_n\) and \(B e_n=\beta_n e_n\), the diagonal factors of \(R\) have symbols \(\alpha_n^{-1/2}\), \(\beta_n^{-1/2}\) on this basis. Equation~\eqref{eq:app1_T} gives
\[
 \mathsf{G}e_n=\mathsf{G}^*e_n=(\alpha_n\beta_n)^{-1/2}e_n .
\]
The auxiliary eigenpairs and their images under Lemma~\ref{lem:transfer} are therefore
\begin{align}
 \mu_n^\pm&=\pm(\alpha_n\beta_n)^{-1/2},&
 w_n^\pm&=\frac{e_n}{\sqrt2}\begin{pmatrix}1\\ \pm1\end{pmatrix},
 \label{eq:app1_aux_T}\\
 \lambda_{n,\mathrm{aux}}^\pm&=(\mu_n^\pm)^{-1}
     =\pm\sqrt{\alpha_n\beta_n},&
 u_{n,\mathrm{aux}}^\pm&=Rw_n^\pm
   =\frac{e_n}{\sqrt2}
       \begin{pmatrix}\alpha_n^{-1/2}\\ \pm\beta_n^{-1/2}\end{pmatrix}.
 \label{eq:app1_aux_H}
\end{align}

For comparison, the direct Dirichlet problem is
\[
 -2p''+3p=\lambda q,\qquad -q''+q=\lambda p,\qquad
 q(0)=q(\pi)=p(0)=p(\pi)=0 .
\]
Its sine coefficients satisfy \(\beta_n p_n=\lambda q_n\) and
\(\alpha_n q_n=\lambda p_n\), so the direct eigenpairs are
\begin{equation}
\label{eq:app1_direct_spectrum}
 \lambda_{n,\mathrm{dir}}^\pm=\pm\sqrt{\alpha_n\beta_n},\qquad
 u_{n,\mathrm{dir}}^\pm=e_n
      \begin{pmatrix}\sqrt{\beta_n}\\ \pm\sqrt{\alpha_n}\end{pmatrix}.
\end{equation}
The two calculations give
\begin{equation}
\label{eq:app1_agreement}
 \lambda_{n,\mathrm{aux}}^\pm=\lambda_{n,\mathrm{dir}}^\pm
   =\pm\sqrt{(n^2+1)(2n^2+3)},\qquad
 u_{n,\mathrm{dir}}^\pm=\sqrt{2\alpha_n\beta_n}\,u_{n,\mathrm{aux}}^\pm.
\end{equation}
The two eigenvectors for each \(n\) span its two-component sine subspace. This independently checks completeness. The restrictions of \(H\) on these subspaces are diagonalizable; applying the sine projections to any root vector shows that it is an eigenvector. The eigenvalues are paired as \(\lambda_n^-=-\lambda_n^+\). For \(s,t\in\{+1,-1\}\), the normalized sine functions give
\[
 \omega(u_{n,\mathrm{dir}}^s,u_{m,\mathrm{dir}}^t)
  =(s-t)\sqrt{\alpha_n\beta_n}\,\delta_{nm}.
\]
The pairing is zero except for opposite signs at the same frequency, as in Theorem~\ref{thm:spectral_properties}.

\subsection{A periodic Hamiltonian system with derivative coupling}
\label{subsec:derivative_coupling}

We next consider a periodic differential model in which \(S\) does not anticommute with \(J\). For context on spectral problems for Hamiltonian partial differential equations, see \cite{DeconinckTrichtchenko2017}. Set
\[
 X=L^2_{\mathrm{per}}(0,2\pi;\mathbb C),\qquad \Hh=X\oplus X,\qquad
 P=I-D^2,\quad D=\frac{d}{dx}.
\]
The periodic realizations of \(D\) and \(P\) have domains \(H^1_{\mathrm{per}}\) and \(H^2_{\mathrm{per}}\), respectively. Their Fourier symbols on \(e_n(x)=(2\pi)^{-1/2}e^{inx}\), \(n\in\mathbb Z\), are \(in\) and \(d_n=1+n^2\). Thus \(D^*=-D\), \(P=P^*\), and they commute as Fourier multipliers. For \(a,b>0\) and \(\varepsilon\in\mathbb R\setminus\{0\}\), define
\begin{equation}
\label{eq:app2_H}
 H=\begin{pmatrix}\varepsilon D&bP\\aP&\varepsilon D\end{pmatrix},
 \qquad D(H)=H^2_{\mathrm{per}}(0,2\pi)^2.
\end{equation}
In the notation of Theorem~\ref{thm:relativeblocks}, take
\(A=\varepsilon D\), \(B_1=bP\), \(C_1=aP\), and \(r=a/b\).
Then \(C_1-rB_1=0\), \(B_1^{-1}\) is trace class, and \(AB_1^{-1}\)
and \(A^*B_1^{-1}\) have symbols \(\pm i\varepsilon n/(bd_n)\)
tending to zero. Thus once \eqref{eq:standing} is verified, the
block criterion gives root-vector completeness directly.
We also verify the original factorization in
Theorem~\ref{thm:keldysh} and compute the spectrum below.

With the same \(J\),
\begin{equation}
\label{eq:app2_L}
 L=JH=\begin{pmatrix}aP&\varepsilon D\\-\varepsilon D&-bP\end{pmatrix}.
\end{equation}
The off-diagonal term in \eqref{eq:app2_L} is symmetric and has relative bound zero with respect to \(\operatorname{diag}(aP,-bP)\), since \(|n|\le\eta(1+n^2)+c_\eta\) for every \(\eta>0\) and some \(c_\eta\). The relative bound can therefore be taken smaller than one, and the Kato--Rellich theorem yields selfadjointness of \(L\) on \(D(H)\) \cite[Chapter~V, Theorem~4.3]{Kato1995}. Then \(H^*=LJ\) on \(D(H)\), since \(J\) preserves this domain. In particular the diagonal entries of \(H^*\) are \(-\varepsilon D\), so \(H\) is not selfadjoint.

Let \(G=abP^2-\varepsilon^2D^2\), the positive multiplier with symbol
\(\gamma_n=ab\,d_n^2+\varepsilon^2n^2\). Fourier multiplication gives
\[
 L^{-1}=
 \begin{pmatrix}bPG^{-1}&\varepsilon DG^{-1}\\
 -\varepsilon DG^{-1}&-aPG^{-1}\end{pmatrix}.
\]
On each Fourier subspace the symbol of \(G\) is \(\gamma_n>0\), and multiplying the two displayed block operators in either order gives the identity. The symbols of \(PG^{-1}\) and \(DG^{-1}\) are, respectively,
\[
 \frac{d_n}{\gamma_n}=O(d_n^{-1}),\qquad
 \frac{in}{\gamma_n}=O(|n|d_n^{-2}).
\]
Both multipliers map \(X\) into \(H^2_{\mathrm{per}}\); thus their block matrix has range in \(D(L)\). These identities hold on \(X\oplus X\) for \(LL^{-1}\) and on \(D(L)\) for \(L^{-1}L\). The two symbols tend to zero, so the matrix is a norm limit of finite-frequency truncations. This proves that \(0\in\rho(L)\) and \(L^{-1}\) is compact. By \eqref{eq:inverse_equivalence}, \(0\in\rho(H)\) and \(H^{-1}=L^{-1}J\) is compact.

\medskip
Write \(L=cI+\widetilde L\) with \(c=(a-b)P/2\),
\(h=(a+b)P/2\), and \(z=\varepsilon D\), where
\[
 \widetilde L=\begin{pmatrix}h&z\\-z&-h\end{pmatrix},\qquad
 \widetilde L^2=(h^2-z^2)I,\qquad W=2(h^2-z^2)^{1/2}.
\]
Scalar multipliers in block expressions act diagonally on \(\Hh\). Since \(W\ge(a+b)P\), the positive and negative branches of \(L\) are \(A_+=(W+(a-b)P)/2\) and \(-A_-=((a-b)P-W)/2\), with \(A_+\ge aP\), \(A_-\ge bP\), and \(A_+A_-=G\). Therefore
\begin{equation}
\label{eq:app2_S}
 S=2\widetilde L W^{-1}=
 \begin{pmatrix}\Phi &V\\-V&-\Phi \end{pmatrix},\qquad
 \Phi =(a+b)PW^{-1},\qquad V=2\varepsilon DW^{-1}.
\end{equation}
In this subsection \(\Phi \) and \(V\) are scalar Fourier multipliers. They satisfy \(\Phi ^*=\Phi \), \(V^*=-V\) and \(\Phi ^2-V^2=I\). With \(X_0=\bigl(\begin{smallmatrix}0&I\\I&0\end{smallmatrix}\bigr)\),
\[
 SJ=\Phi X_0-VI,\qquad JS=-\Phi X_0-VI,\qquad SJ+JS=-2VI\ne0.
\]
The projections \(\Pi_\pm=(I\pm S)/2\) are the positive and negative spectral projections of \(L\). As \(\widetilde L\Pi_\pm=\pm(W/2)\Pi_\pm\), one has
\[
 L=A_+\Pi_+-A_-\Pi_-,\qquad |L|=A_+\Pi_++A_-\Pi_- .
\]
Set
\[
 \alpha=\tfrac12(A_+^{-1/2}+A_-^{-1/2}),\qquad
 \beta=\tfrac12(A_+^{-1/2}-A_-^{-1/2}).
\]
Then
\begin{equation}
\label{eq:app2_R}
 R=A_+^{-1/2}\Pi_++A_-^{-1/2}\Pi_-=\alpha I+\beta S
 =\begin{pmatrix}\mathsf A&\mathsf B\\-\mathsf B&\mathsf E\end{pmatrix},
\quad
 \begin{aligned}
 \mathsf A&=\alpha+\beta \Phi ,\\
 \mathsf B&=\beta V,\\
 \mathsf E&=\alpha-\beta \Phi .
 \end{aligned}
\end{equation}
The entries of \(R\) commute. Since \(\Phi ^2-V^2=I\),
\[
 \mathsf A\mathsf E+\mathsf B^2
 =\alpha^2-\beta^2(\Phi ^2-V^2)
 = (A_+A_-)^{-1/2}=G^{-1/2},
 \qquad RX_0R=G^{-1/2}X_0 .
\]
Substituting \(SJ=\Phi X_0-VI\) and \(JS=-\Phi X_0-VI\) into
\eqref{eq:keldysh_decomposition} gives
\begin{equation}
\label{eq:app2_T0Q}
 T=T_0+Q,\qquad T_0=\Phi G^{-1/2}X_0,\qquad Q=-VR^2 .
\end{equation}
Equivalently, the full auxiliary matrix is
\begin{equation}
\label{eq:app2_T}
 T=\begin{pmatrix}
 -V(\mathsf A^2-\mathsf B^2)&\Phi G^{-1/2}-V\mathsf B(\mathsf A+\mathsf E)\\
 \Phi G^{-1/2}+V\mathsf B(\mathsf A+\mathsf E)&-V(\mathsf E^2-\mathsf B^2)
 \end{pmatrix}.
\end{equation}

\medskip
For a Fourier multiplier on \(\Hh\), use the subscript \(n\) for its restriction to \(\{e_nu:u\in\mathbb C^2\}\), identified with \(\mathbb C^2\). Define
\[
 \Delta_n=\bigl((a+b)^2d_n^2+4\varepsilon^2n^2\bigr)^{1/2},\quad
 k_n=\frac{(a+b)d_n}{\Delta_n},\quad v_n=\frac{2i\varepsilon n}{\Delta_n}.
\]
Thus \(k_n,v_n\) are the scalar symbols of \(\Phi ,V\) and \(\Delta_n\) is that of \(W\). Equation~\eqref{eq:app2_T0Q} gives
\[
 T_{0,n}=\frac{k_n}{\sqrt{\gamma_n}}\begin{pmatrix}0&1\\1&0\end{pmatrix}.
\]
Its eigenvalues are \(\pm k_n/\sqrt{\gamma_n}\), with \(k_n>0\) for every \(n\), so \(T_0\) is injective. As \(\gamma_n\ge ab\,d_n^2\) and \(k_n\le1\), the Schatten sum satisfies
\[
 \sum_j s_j(T_0)^p
 = 2\sum_{n\in\mathbb Z}\left(\frac{k_n}{\sqrt{\gamma_n}}\right)^p
 \le 2(ab)^{-p/2}\sum_{n\in\mathbb Z}(1+n^2)^{-p}<\infty
 \qquad(p>1/2),
\]
where \(s_j(T_0)\) are the singular values counted with multiplicity.

Define \(C_0\) by its Fourier blocks
\begin{equation}
\label{eq:app2_C}
 (C_0)_n=-\frac{v_n\sqrt{\gamma_n}}{k_n}
   \begin{pmatrix}0&1\\1&0\end{pmatrix} R_n^2 .
\end{equation}
Equation~\eqref{eq:app2_T0Q} gives \(T_{0,n}(C_0)_n=-v_nR_n^2=Q_n\). The lower bounds for \(A_\pm\) imply
\[
 \|R_n^2\|\le\frac{1}{\min(a,b)d_n}.
\]
Also \(\sqrt{\gamma_n}=O(d_n)\), \(k_n^{-1}=O(1)\), and \(v_n=O(|n|/d_n)\). Thus
\[
 \|(C_0)_n\|\le \frac{|v_n|\sqrt{\gamma_n}}{k_n}\,\|R_n^2\|
 =O\!\left(\frac{|n|}{1+n^2}\right).
\]
The multiplier \(C_0\) is bounded, and if \(C_0^{(N)}\) retains only the blocks with \(|n|\le N\), then
\(\|C_0-C_0^{(N)}\|=\sup_{|n|>N}\|(C_0)_n\|\to0\).
Therefore \(C_0\) is compact. The block identity \(T_{0,n}(C_0)_n=Q_n\) gives \(Q=T_0C_0\) on \(\Hh\), so the root vectors of \(H\) are complete by Theorem~\ref{thm:keldysh}.

\medskip
The eigenvalues of \(L_n\) are
\[
 \ell_n^\pm=\frac{(a-b)d_n\pm\Delta_n}{2},\qquad
 \ell_n^+>0>\ell_n^-,\quad \ell_n^+(-\ell_n^-)=\gamma_n .
\]
Hence
\[
 \det R_n=(\ell_n^+(-\ell_n^-))^{-1/2}=\gamma_n^{-1/2},\qquad
 \tr R_n^2
 =\frac{1}{\ell_n^+}+\frac{1}{-\ell_n^-}
 =\frac{\Delta_n}{\gamma_n}.
\]
As \(\det S_n=-1\) and \(\det J=1\), one obtains
\(\det T_n=(\det R_n)^2\det S_n\det J=-\gamma_n^{-1}\).
The diagonal entries of \(T_{0,n}\) vanish, so
\(\tr T_n=-v_n\tr R_n^2=-2i\varepsilon n/\gamma_n\). The characteristic equation of \(T_n\) and its roots are
\begin{equation}
\label{eq:app2_aux_eigenvalues}
 \gamma_n\mu^2+2i\varepsilon n\mu-1=0,\qquad
 \mu_n^\pm=\frac{-i\varepsilon n\pm\sqrt{ab}\,d_n}{\gamma_n}.
\end{equation}
Let \(t_{ij,n}\) be the entries of \(T_n\) in \eqref{eq:app2_T}. The diagonal entries are purely imaginary, since \(V_n\) is imaginary and the symbols of \(\mathsf A^2-\mathsf B^2\) and \(\mathsf E^2-\mathsf B^2\) are real. Both roots in \eqref{eq:app2_aux_eigenvalues} have nonzero real part. Therefore \(t_{12,n}\ne0\): otherwise \(T_n\) would be triangular with imaginary eigenvalues. We may take
\[
 w_n^\pm=e_n\bigl(t_{12,n},\ \mu_n^\pm-t_{11,n}\bigr)^{\mathsf T}.
\]
By Lemma~\ref{lem:transfer}, \(u_{n,\mathrm{aux}}^\pm=Rw_n^\pm\ne0\) is an eigenvector of \(H\) with eigenvalue
\begin{equation}
\label{eq:app2_aux_H}
 \lambda_{n,\mathrm{aux}}^\pm=(\mu_n^\pm)^{-1}
   =i\varepsilon n\pm\sqrt{ab}\,d_n .
\end{equation}
The two Fourier coefficients of \(u_{n,\mathrm{aux}}^\pm\), obtained from \eqref{eq:app2_R}, are
\[
 \begin{pmatrix}
 \mathsf A_n t_{12,n}+\mathsf B_n(\mu_n^\pm-t_{11,n})\\
 -\mathsf B_n t_{12,n}+\mathsf E_n(\mu_n^\pm-t_{11,n})
 \end{pmatrix}.
\]
For comparison, direct elimination in the Fourier equations of \eqref{eq:app2_H} gives \((\lambda-i\varepsilon n)^2=ab\,d_n^2\) and
\begin{equation}
\label{eq:app2_direct_spectrum}
 \lambda_{n,\mathrm{dir}}^\pm=i\varepsilon n\pm\sqrt{ab}\,d_n,\qquad
 u_{n,\mathrm{dir}}^\pm=e_n
   \begin{pmatrix}\sqrt b\\\pm\sqrt a\end{pmatrix}.
\end{equation}
In particular,
\begin{equation}
\label{eq:app2_agreement}
 \lambda_{n,\mathrm{aux}}^\pm=\lambda_{n,\mathrm{dir}}^\pm
   =i\varepsilon n\pm\sqrt{ab}(1+n^2),\qquad
 \operatorname{span}\{u_{n,\mathrm{aux}}^\pm\}
    =\operatorname{span}\{u_{n,\mathrm{dir}}^\pm\}
\end{equation}
for each sign separately. To see the second equality, any nonzero solution of the \(n\)th block equation with this eigenvalue has first coefficient nonzero and ratio of second to first coefficient \((\lambda-i\varepsilon n)/(bd_n)=\pm\sqrt{a/b}\).

The two eigenvectors in \eqref{eq:app2_direct_spectrum} span their Fourier subspace for each \(n\). Thus the eigenvectors themselves are complete in this example. Every Fourier block is diagonalizable, and projecting the root-vector equation onto each block shows that the root subspaces coincide with the eigenspaces. Writing \(\lambda_n^\pm\) for the common eigenvalues, we have \(\lambda_n^\mp=-\overline{\lambda_n^\pm}\) and \(\lambda_{-n}^\pm=\overline{\lambda_n^\pm}\). Moreover,
\[
 \omega(u_{n,\mathrm{dir}}^s,u_{m,\mathrm{dir}}^t)
  =(s-t)\sqrt{ab}\,\delta_{nm},\qquad s,t\in\{+1,-1\}.
\]
For the only nonzero pairings, \(n=m\) and \(t=-s\), one has \(\lambda_n^s+\overline{\lambda_n^t}=0\), in agreement with Theorem~\ref{thm:spectral_properties}.

The nonzero-frequency eigenvalues in \eqref{eq:app2_direct_spectrum} lie off both coordinate axes. Indeed \eqref{eq:directentries} gives \(Z=(a+b)P/2\) with polar
factor \(I\), whereas \(D_+-D_-=2i\varepsilon D\ne0\).
This independently rules out anticommutation by Theorem~\ref{thm:rotation}.
The relative diagonal terms \((bP)^{-1}(\varepsilon D)\) and \((aP)^{-1}(-\varepsilon D)\) have nonzero imaginary symbols. Neither is symmetric, so the hypotheses of \cite[Theorems~3.5--3.6]{WuChenTam2026} do not apply.

\section{Conclusions}
\label{sec:conclusions}

The two bounded intertwining maps show that \(H\) and \(T=RSJR\) have equivalent completeness properties for eigenvectors and for root vectors. Under anticommutation the eigenvectors are complete and the spectrum is real and semisimple. If \(T_0\) has finite Schatten order and \(T=T_0(I+C_0)\) with \(C_0\) compact, injectivity of \(T_0\) follows from the factorization and Keldysh's theorem yields completeness of the root vectors. For Hamiltonian matrices the two criteria in Theorem~\ref{thm:rotation}
distinguish the general domain case from the case in which direct
combinations of the entries are defined on a common domain.
The periodic example shows how a derivative coupling can destroy anticommutation while leaving the relative perturbation compact. In the Dirichlet example the construction does not require the two Sturm--Liouville operators to commute. The general conclusions concern density of root-vector spans, not convergence of an ordered spectral expansion.

\section*{Acknowledgments}
The authors acknowledge support from the Natural Science Foundation of Inner Mongolia (grants 2022ZD05 and 2026MS0313) and the Research Start-up Fund of Inner Mongolia University of Technology (grant BS2025078). This work was also supported by the Key Laboratory of Infinite-dimensional Hamiltonian System and Its Algorithm Application (Inner Mongolia Normal University), Ministry of Education (grant 2023KFZD01).

\section*{Declaration of competing interest}
The authors declare that they have no known competing financial interests or personal relationships that could have appeared to influence the work reported in this paper.

\section*{Data availability}
No empirical data were used. The operator models and calculations are specified in the article.

\bibliographystyle{unsrt}
{\small\bibliography{references}}
\end{document}